\documentclass[11pt,a4paper]{article}
\usepackage[utf8]{inputenc}
\usepackage[T1]{fontenc}
\usepackage{amsmath, amssymb, amsthm}
\usepackage{graphicx, microtype}
\usepackage[space]{grffile}
\usepackage{geometry}
\usepackage{algorithm}
\usepackage{algpseudocode}

\newtheorem{definition}{Definition}[section]
\newtheorem{proposition}[definition]{Proposition}
\newtheorem{theorem}[definition]{Theorem}

\title{\textbf{Gauge Invariance and Degenerate Riemannian Metrics: An Extension on Surfaces of Revolution}}

\author{Simran Raina$^{1*}$ and Gauree Shanker$^{1\dagger}$\\[0.3cm]
\small $^{1}$ Department of Mathematics and Statistics,\\
\small Central University of Punjab, Bathinda, Punjab-151401, India.}

\date{}

\begin{document}
\maketitle
\let\thefootnote\relax\footnotetext{$^*$simranraina652@gmail.com}
\let\thefootnote\relax\footnotetext{$^\dagger$corresponding author, Email: gauree.shanker@cup.edu.in}
\begin{abstract}
Gauge invariance provides a geometric way of separating genuine shape changes from changes caused solely by reparameterization. In particular, Tumpach's framework constructs a degenerate Riemannian metric for parameterized surfaces that assigns zero length to tangential coordinate shifts, ensuring that only perpendicular movements altering the physical geometry are counted as shape deformations. In this paper, we formulate this viewpoint explicitly for the structured class of surfaces of revolution. Using the generating profile curve and azimuthal angle, we derive the induced degenerate metric, analyze the effects of rotational $\mathrm{SO}(2)$ symmetry, ambient $\mathrm{SO}(3)$ motions, and surface diffeomorphisms, and characterize the resulting quotient shape space. Exploiting axisymmetry collapses both first-order and second-order elastic surface metrics into one-dimensional integrals along the profile curve and extends the framework to pole-free genus-$1$ toroidal surfaces. We illustrate our formulation on the sphere, cylinder, and torus, using a meridional--angular coordinate grid to align and compare shapes. All geometric diagrams and numerical visualizations in this paper are generated by the authors to illustrate this extension of Tumpach's gauge-invariant framework to surfaces of revolution.
\end{abstract}


\section{Introduction}
Shape analysis seeks to distinguish intrinsic changes in the geometry of an object from variations introduced merely by its coordinate parameterization~\cite{bauer2014overview, spivak1999comprehensive, srivastava2016functional}. While parameterization offers a convenient framework for describing an embedded surface in $\mathbb{R}^3$, the specific choice of coordinates remains external to the surface's intrinsic geometric structure. Two surfaces represent the same geometric shape when their parameterizations differ only by admissible reparameterizations and rigid motions; differences remaining after alignment are interpreted as genuine geometric deformations. Consequently, a meaningful geometric comparison must be independent of the particular parameterization used to represent the surface.

This principle is central to the gauge-invariant framework of Tumpach~\cite{tumpach2016gauge}. The core idea is to treat reparameterizations as gauge transformations and to construct a metric whose degenerate directions coincide precisely with the infinitesimal generators of those transformations. In the framework developed by Tumpach et al.~\cite{tumpach2016gaugeinvariant}, the normal component of the velocity along a path of surfaces captures genuine geometric deformation, whereas tangential components correspond to reparameterization.

The present paper specializes this viewpoint to surfaces of revolution. A surface of revolution possesses intrinsic rotational symmetry and is generated by a planar profile curve together with an azimuthal angular coordinate. By exploiting this structure, we derive explicit formulas for the induced metric, unit normal field, area element, and gauge directions.

\noindent\textbf{Summary of Main Results.}
Extending Tumpach's gauge-invariant elastic framework~\cite{tumpach2016gauge, tumpach2016gaugeinvariant} to surfaces of revolution, we establish: discrete normal-residual registration $G_{\mathrm{grid}}$ on $m \times n$ grids separating angular phase shifts from genuine shape deformations (Propositions~3.2 and~3.4); the equivariance identity $(\sigma \circ \varphi_\theta)(u, v) = R_z(\theta)\sigma(u, v)$ linking intrinsic azimuthal shifts to ambient axial rotations (Proposition~3.11); time-dependent axisymmetric gauge invariance (Theorem~4.1) and $\mathrm{SO}(3)$-to-$\mathrm{SO}(2)$ rotational alignment reduction via second-moment diagonalization (Proposition~4.3); 1D $f(u)$-weighted profile collapses for both first- and second-order elastic metrics (Theorem~4.6 and Proposition~6.3); and pole-free curvature stability with the gauge reduction $\mathcal{G}_{\mathrm{genus\text{-}1}} = \mathrm{Diff}^+(S^1) \times \mathrm{SO}(2)$ on genus-$1$ toroidal surfaces (Theorem~6.4).

The paper is organized as follows. Section~2 introduces the differential geometric preliminaries. Section~3 discusses shape comparison, grid generation, alignment, and geodesics on surfaces of revolution. Section~4 develops gauge transformations, global moment alignment, and the 1D collapse of the first-order degenerate metric. Section~5 presents illustrative examples on classical geometries. Finally, Section~6 derives the curvature formulae, simplifies the second-order elastic metric, and extends the framework to genus-$1$ toroidal surfaces.

\noindent\textbf{Important Distinction.} For an ordinary surface of revolution, the first fundamental form induced from $\mathbb{R}^3$ is a non-degenerate Riemannian metric. In contrast, the degeneracy in our framework is deliberately introduced along directions corresponding to reparameterization. Thus,
\[
\text{ordinary induced metric} \neq \text{gauge-degenerate metric}.
\]
The former measures all tangent directions, whereas the latter assigns zero length to tangential gauge (reparameterization) directions.

\section{Preliminaries}
\begin{figure}[ht]
    \centering
    \includegraphics[width=0.4\linewidth]{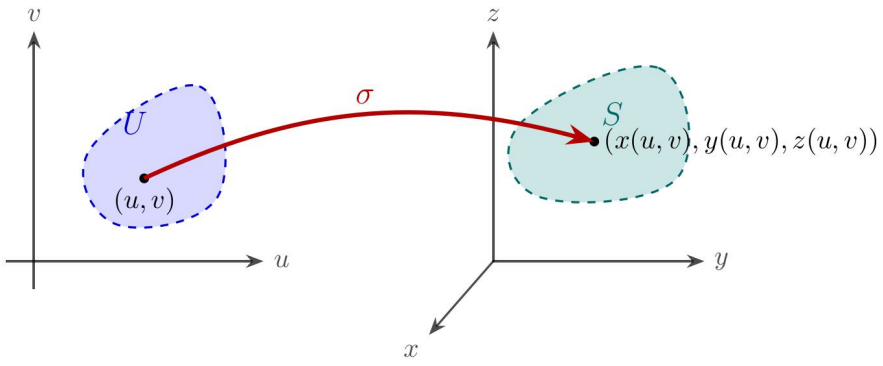}
    \caption{The parameterization map $\sigma : U \to S$ sending $(u, v) \mapsto (x(u, v), y(u, v), z(u, v))$.}
    \label{fig:1}
\end{figure}

A parameterized surface in $\mathbb{R}^3$ is defined by a smooth vector-valued immersion
\[
\sigma(u, v) = \bigl(x(u, v), \, y(u, v), \, z(u, v)\bigr)
\]
mapping parameters from a planar domain $U \subset \mathbb{R}^2$ into spatial coordinates in $S \subset \mathbb{R}^3$~\cite{bauer2014constructing, bauer2014overview} (see Figure~\ref{fig:1}). Because distinct parameterizations can trace the exact same geometric locus in $\mathbb{R}^3$, changing coordinates does not inherently alter the underlying geometry.

\begin{figure}[ht]
    \centering
    \includegraphics[width=0.35\linewidth]{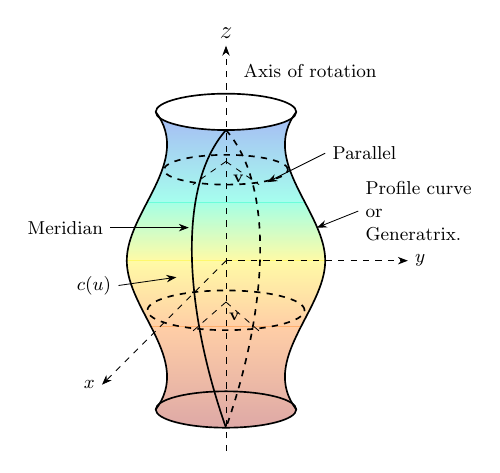}
    \caption{A surface of revolution generated by rotating a planar profile curve $c(u)$ around the $z$-axis.}
    \label{fig:2}
\end{figure}

\begin{definition}~\cite{caglioti2002shape,docarmo1976,pressley2010}
A \emph{surface of revolution} $S \subset \mathbb{R}^3$ is generated by rotating a planar curve---referred to as the \emph{profile curve} or \emph{generatrix}---about a coplanar axis of rotation. The circular paths traced by points on the profile curve during rotation are called \emph{parallels}, while the curves obtained at fixed angles of rotation around the axis constitute \emph{meridians}. Without loss of generality, we choose the $z$-axis as the axis of rotation and restrict the generating curve to the $xz$-plane (see Figure~\ref{fig:2}).
\end{definition}

\begin{figure}[http]
    \centering
    \includegraphics[width=0.5\linewidth]{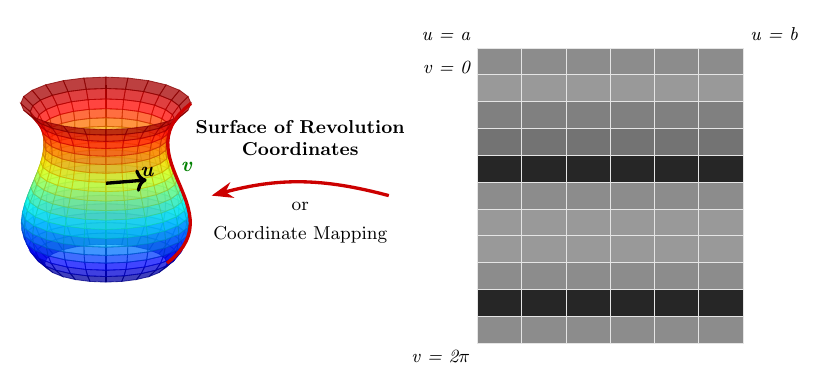}
    \caption{Coordinate mapping from the $(u, v)$ parameter domain onto a surface of revolution.}
    \label{fig:3}
\end{figure}

Let the generating planar profile curve be parameterized by arc length as
\begin{equation}
c(u) = \bigl(f(u), \, 0, \, g(u)\bigr), 
\label{eq:arclength}
\end{equation}
\text{with} $\bigl(f'(u)\bigr)^2 + \bigl(g'(u)\bigr)^2 = 1$.
Rotating $c(u)$ around the vertical $z$-axis yields the continuous parameterization
\begin{equation}
\sigma(u, v) = \big(f(u)\cos v,\; f(u)\sin v,\; g(u)\big),\qquad (u, v) \in I \times [0, 2\pi),
\label{eq:rev_param}
\end{equation}
where $I = [a, b] \subset \mathbb{R}$ is the meridional parameter interval along $c(u)$ (with $I = [0, \pi]$ for standard spherical parameterizations, $I = [0, H]$ for a cylinder of height $H$, and $I = \mathbb{R}/2\pi\mathbb{Z}$ for a closed genus-$1$ torus), and $v \in [0, 2\pi)$ is the azimuthal angular parameter along each parallel (see Figure~\ref{fig:3}).

To be mathematically precise, we consider orientable genus-$0$ or genus-$1$ smooth compact surfaces in $\mathbb{R}^3$ that remain invariant under rotations about the $z$-axis. Because these configurations are uniquely determined by a planar generating curve, they provide a structured testbed for analyzing gauge invariance under constrained deformations.

\begin{figure}[ht]
    \centering
    \includegraphics[width=0.4\linewidth]{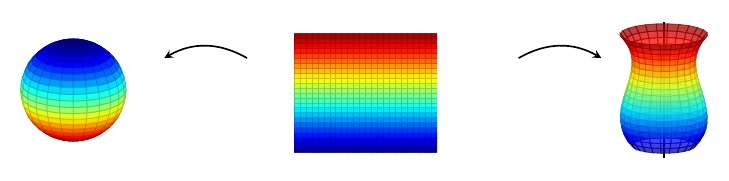}
    \caption{Discrete coordinate grid parameterization of the sphere and a surface of revolution.}
    \label{fig:4}
\end{figure}

Mathematically, a parameterization of a surface of revolution is a diffeomorphism from a canonical 2D parameter domain onto the surface in $\mathbb{R}^3$. In discrete computational settings, this mapping is represented over an $m \times n$ grid of parameter vertices:
\begin{itemize}
    \item The index $i \in \{1, \dots, m\}$ steps along the meridional profile curve parameter $u$.
    \item The index $j \in \{1, \dots, n\}$ steps along the azimuthal angular coordinate $v$.
\end{itemize}
A discrete parameterization is thus stored as a three-sheeted $(m \times n)$ coordinate array---one sheet each for $x$, $y$, and $z$---where each cell $(i, j)$ holds the spatial coordinates $P_{ij} = (x_{ij}, y_{ij}, z_{ij})$
~\cite{kurtek2013landmark} (see Figure~\ref{fig:4}). 

\begin{figure}[ht]
    \centering
    \includegraphics[width=0.5\linewidth]{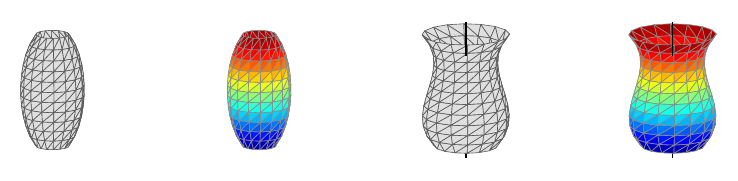}
    \caption{Triangulated surfaces of revolution and their color-mapped parameterized counterparts.}
    \label{fig:5}
\end{figure}

The triangulated mesh counterpart provides a discrete surface representation, shown both as raw wireframes and color-mapped parameterizations (see Figure~\ref{fig:5}).

While triangulation discretizes the continuous geometry into vertices and edges, establishing a consistent surface parameterization across unstructured meshes remains a central challenge. Visualizing a diffeomorphism on a surface of revolution involves tracking how a smooth, bijective map deforms a curvilinear grid wrapped around the surface. The collection of all smooth, orientation-preserving diffeomorphisms forms the Fr\'echet Lie group $\operatorname{Diff}^+(S)$~\cite{tumpach2016gauge}, whose infinitesimal generators are smooth tangent vector fields dictating the instantaneous velocity of surface points at time $t$.

\begin{figure}[ht]
    \centering
    \includegraphics[width=0.9\linewidth]{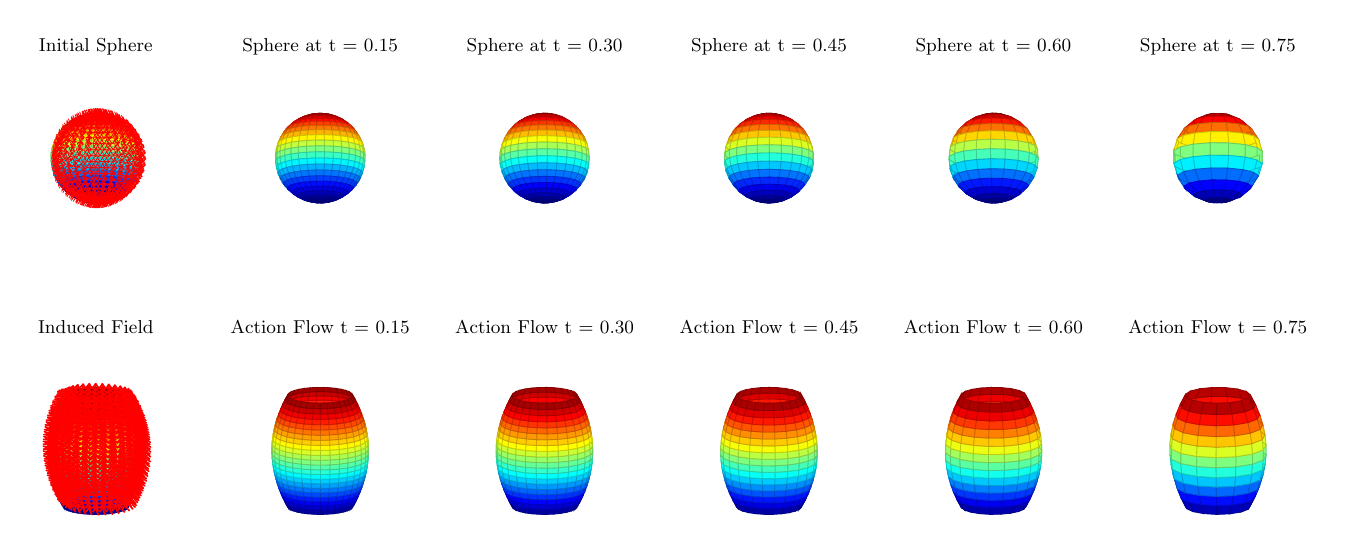}
    \caption{A vector field on the sphere (upper left) and a path of diffeomorphisms having this vector field as initial velocity at $t = 0$ (top row). Bottom row: induced action of this diffeomorphism path on a surface of revolution and its corresponding vector field.}
    \label{fig:6}
\end{figure}

In shape analysis, $\operatorname{Diff}^+(S)$ acts on the right by precomposition: $\sigma \mapsto \sigma \circ \varphi$. Numerically, deformed coordinate grids are evaluated via two-dimensional interpolation schemes (such as bicubic splines) along the diffeomorphism path (see Figure~\ref{fig:6}).

\begin{figure}[ht]
    \centering
    \includegraphics[width=0.8\linewidth]{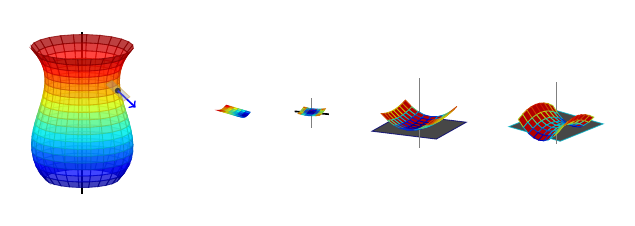}
    \caption{From left to right: a surface of revolution with its tangent plane and normal at a point on the upper neck, a local neighborhood, the rotated neighborhood, a close-up, and the approximating second-order osculating paraboloid.}
    \label{fig:7}
\end{figure}

While the tangent plane and normal vector provide a first-order local description of the surface, second-order variations capture its principal curvatures (see Figure~\ref{fig:7}).

Under the arc-length condition~\eqref{eq:arclength}, the standard Riemannian metric induced on the surface of revolution~\eqref{eq:rev_param} by the first fundamental form is
\begin{equation}
ds^2 = E\,du^2 + 2F\,du\,dv + G\,dv^2 = du^2 + f(u)^2\,dv^2,
\label{eq:induced_metric}
\end{equation}
where $E = \langle \sigma_u, \sigma_u \rangle = 1$, $F = \langle \sigma_u, \sigma_v \rangle = 0$, and $G = \langle \sigma_v, \sigma_v \rangle = f(u)^2$.\\
Differentiating the parameterization~\eqref{eq:rev_param} gives the orthogonal tangent basis vectors
\begin{align}
\sigma_u &= \bigl(f'(u)\cos v, \, f'(u)\sin v, \, g'(u)\bigr), \label{eq:sigma_u} \\
\sigma_v &= \bigl(-f(u)\sin v, \, f(u)\cos v, \, 0\bigr), \label{eq:sigma_v}
\end{align}
spanning the tangent plane $T_{\sigma(u,v)}S = \operatorname{span}\{\sigma_u, \sigma_v\}$. 
 The outward-pointing unit normal vector field (for a counter-clockwise oriented profile curve in the $xz$-plane with $x > 0$) is given by
\begin{equation}
\mathbf{N}(u, v) = \bigl(g'(u)\cos v,\, g'(u)\sin v,\, -f'(u)\bigr),
\end{equation}
satisfying $\langle \mathbf{N}, \sigma_u \rangle = 0$ and $\langle \mathbf{N}, \sigma_v \rangle = 0$.

\section{Shape Comparison and Shape Alignment}

\subsection{Role of the Coordinate Grid}
For a surface of revolution parameterized by $\sigma(u, v)$, the parameter domain naturally induces a two-dimensional coordinate grid: curves of constant $v$ trace \emph{meridians}, while curves of constant $u$ trace \emph{parallels}. This grid provides a direct mechanism for visualizing point-to-point correspondence between two parameterizations.

To compare two parameterized surfaces meaningfully, one must decompose pointwise coordinate discrepancies into three distinct components:
\begin{enumerate}
    \item tangential displacement induced by reparameterization;
    \item ambient displacement caused by rigid transformations (e.g., rotations);
    \item intrinsic normal deformation of the underlying geometric shape.
\end{enumerate}
The coordinate grid acts as a registration device: rather than defining a new metric, it visually highlights parameterization discrepancies that are quotiented out by the gauge-invariant construction.

\subsection{Robustness Under Reparameterization}
\begin{figure}[ht]
    \centering
    \includegraphics[width=0.7\linewidth]{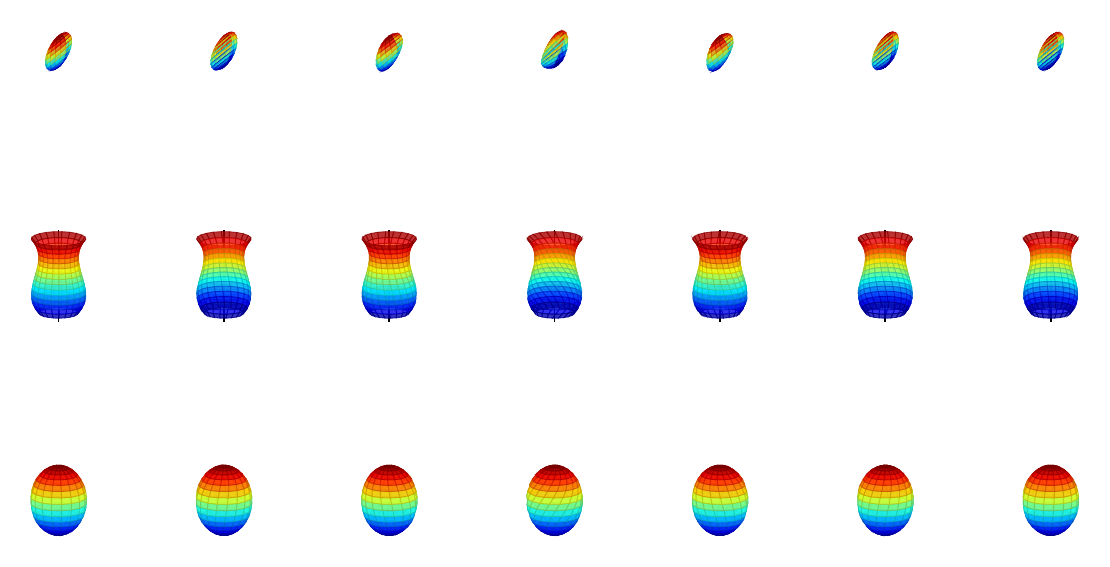}
    \caption{Robustness of geometric shape descriptors under reparameterization. From bottom to top: a path of diffeomorphisms acting on the unit sphere (bottom), the induced reparameterizations on a surface of revolution (middle), and the corresponding approximating ellipsoids derived from the second-moment matrix (top).}
    \label{fig:8}
\end{figure}

A geometric descriptor used for rigid alignment must capture the intrinsic shape and axis orientation of the surface of revolution independently of its coordinate parameterization~\cite{caglioti2002shape}.
 The invariance of the approximating inertia ellipsoid across distinct reparameterizations of a surface of revolution (middle row) induced by precomposing a reference immersion with a path of diffeomorphisms of the unit sphere (bottom row) (see Figure~\ref{fig:8}).

\subsection{Meridional--Angular Grid}
\begin{definition}
Let $\sigma : [a, b] \times [0, 2\pi) \to \mathbb{R}^3$ be a regular surface of revolution. Given a partition $a = u_1 < u_2 < \dots < u_m = b$ of the meridional interval and a uniform angular partition $v_j = \frac{2\pi(j - 1)}{n}$ for $j = 1, \dots, n$, the \emph{meridional--angular grid} is the mesh induced on $\sigma$ by the parameter lines $u = u_i$ (\emph{parallels}) and $v = v_j$ (\emph{meridians}), with \emph{grid nodes} given by $P_{ij} = \sigma(u_i, v_j)$ for $1 \leq i \leq m$ and $1 \leq j \leq n$.
\end{definition}

\subsubsection{Grid-Based Shape Comparison}
Consider two surfaces of revolution $\sigma_1$ and $\sigma_2$ parameterized over the same domain with profile curves $(f_1, g_1)$ and $(f_2, g_2)$. Sampling both surfaces at $(u_i, v_j)$ yields the pointwise displacement $D_{ij} = \sigma_2(u_i, v_j) - \sigma_1(u_i, v_j)$. Projecting onto the unit normal $\mathbf{N}_1(u_i, v_j)$ isolates the normal component $h_{ij} = \langle D_{ij}, \mathbf{N}_1(u_i, v_j) \rangle$.

\begin{proposition}
Let $\sigma_1(u, v) = \bigl(f_1(u)\cos v, f_1(u)\sin v, g_1(u)\bigr)$ be a reference surface of revolution defined over a parameter domain $\Omega_0 \subset \mathbb{R}^2$. Along a smooth family of reparameterizations $\sigma_2(u, v, t) = (\sigma_1 \circ \varphi_t)(u, v)$, where $\varphi_t : \Omega_0 \to \Omega_0$ satisfies $\varphi_0 = \mathrm{id}$, the initial velocity field $W = \left.\frac{\partial \sigma_2}{\partial t}\right|_{t=0}$ is purely tangential, and its projection onto the unit normal field $\mathbf{N}_1$ vanishes identically:
\begin{equation}
h(u, v) = \langle W, \mathbf{N}_1 \rangle = 0.
\end{equation}
For finite deformations, letting $\Delta u_i = u_{i+1} - u_i$ and $\Delta v = \frac{2\pi}{n}$, the continuous gauge-invariant $L^2$ normal shape energy admits the left-endpoint Riemann-sum discretization:
\begin{equation}
G_{\mathrm{grid}} = \sum_{i=1}^{m-1} \sum_{j=1}^{n} h_{ij}^2 f_1(u_i)\sqrt{(f_1'(u_i))^2 + (g_1'(u_i))^2}\,\Delta u_i\,\Delta v.
\end{equation}
\end{proposition}
\begin{proof}
Let $\varphi_t(u, v) = \bigl(\Phi(u, v, t), \Theta(u, v, t)\bigr)$ be a smooth family of domain diffeomorphisms on $\Omega_0$ with initial velocity components $(\alpha, \beta) = (\partial_t \Phi, \partial_t \Theta)\big|_{t=0}$. Differentiating the reparameterized immersion $\sigma_2(u, v, t) = \sigma_1\bigl(\Phi(u, v, t), \Theta(u, v, t)\bigr)$ with respect to $t$ at $t=0$ via the chain rule yields the initial velocity vector field:
\[
W(u, v) = \alpha(u, v)\,\sigma_{1,u}(u, v) + \beta(u, v)\,\sigma_{1,v}(u, v).
\]
Because $\sigma_{1,u}$ and $\sigma_{1,v}$ span the tangent plane $T_{\sigma_1(u,v)}S_1$ at every regular point, the unit normal field $\mathbf{N}_1$ is orthogonal to both basis vectors ($\langle \sigma_{1,u}, \mathbf{N}_1 \rangle = \langle \sigma_{1,v}, \mathbf{N}_1 \rangle = 0$). Projecting $W$ onto the normal field $\mathbf{N}_1$ yields
\[
h(u, v) = \langle W, \mathbf{N}_1 \rangle = \alpha(u, v) \cdot 0 + \beta(u, v) \cdot 0 = 0,
\]
confirming that first-order reparameterizations generate no normal displacement.

To construct the discrete energy $G_{\mathrm{grid}}$, consider the continuous gauge-invariant $L^2$ functional $\mathcal{E}_{\mathrm{shape}}$ integrated over the surface area element $dA_1 = \sqrt{EG - F^2}\,du\,dv$.\\
For a standard surface of revolution, the first fundamental form coefficients are $E = (f_1')^2 + (g_1')^2$, $F = 0$, and $G = f_1^2$, giving
\begin{equation}
\mathcal{E}_{\mathrm{shape}} = \iint_{S_1} (h(u,v))^2 f_1(u) \sqrt{\bigl(f_1'(u)\bigr)^2 + \bigl(g_1'(u)\bigr)^2}\,du\,dv.
\end{equation}
Approximating $\mathcal{E}_{\mathrm{shape}}$ with a left-endpoint Riemann sum over the rectangular parameter steps $\Delta u_i$ and $\Delta v$ evaluated at the grid nodes $(u_i, v_j)$ yields equation (8).
\end{proof}

\subsection{Symmetry Subgroups}
\begin{enumerate}
    \item \textbf{Azimuthal $\operatorname{SO}(2)$ Symmetry:} Planar rotations around the $z$-axis are represented by
    \begin{equation}
    R_z(\theta) = \begin{pmatrix} \cos\theta & -\sin\theta & 0 \\ \sin\theta & \cos\theta & 0 \\ 0 & 0 & 1 \end{pmatrix}, \qquad \theta \in \mathbb{R}/2\pi\mathbb{Z},
    \label{eq:so2}
    \end{equation}
    inducing the coordinate shift $v \mapsto v + \theta$ without altering the geometric surface.
    \item \textbf{Ambient $\operatorname{SO}(3)$ Rotations:} Rigid spatial rotations $A \in \operatorname{SO}(3) = \{A \in \mathbb{R}^{3\times 3} \mid A^{\top}A = I, \, \det A = 1\}$ act on the left via $\sigma \mapsto A\sigma$, changing spatial orientation while preserving intrinsic shape~\cite{docarmo1976}.
\end{enumerate}

\subsubsection{Alignment Before Comparison}
For large deformations, finite differences $D_{ij}$ introduce nonlinear tangential errors if the coordinate grids are misaligned. Consequently, ambient rigid motions and domain reparameterizations must be factored out prior to evaluating the normal residual.

\begin{definition}~\cite{tumpach2016gaugeinvariant}
Given two parameterized surfaces $\sigma_1$ and $\sigma_2$, \emph{shape alignment} is the task of finding a rigid rotation $A \in \operatorname{SO}(3)$ and a valid reparameterization $\varphi \in \mathcal{G}$---where $\mathcal{G}$ denotes the gauge group of symmetry-preserving coordinate transformations---that best match $\sigma_2$ to $\sigma_1$. In other words, we choose $A$ and $\varphi$ so that the aligned surface
\[
\tilde{\sigma}_2 = A \circ \sigma_2 \circ \varphi
\]
minimizes the pointwise difference relative to $\sigma_1$.
\end{definition}

\begin{proposition}
Let $\sigma_1(u, v) = \sigma(u, v)$ and $\sigma_2(u, v) = \sigma(u, v + \theta)$ be two parameterizations of a surface of revolution differing only by a constant angular phase shift $\theta \in [0, 2\pi)$. After applying the angular reparameterization $\varphi(u, v) = (u, v - \theta)$ (or equivalently, the left action of an axial rigid rotation $R_z(-\theta) \in \operatorname{SO}(3)$), the aligned surfaces satisfy $\tilde{\sigma}_2 = \sigma_1$ and the normal residual vanishes identically:
\begin{equation}
h(u, v) = \langle \tilde{\sigma}_2(u, v) - \sigma_1(u, v), \, \mathbf{N}_1(u, v) \rangle = 0.
\end{equation}
Conversely, suppose $\sigma_1$ and $\sigma_2$ lie in distinct $\mathrm{SO}(3) \times \mathcal{G}$ orbits and that the aligned surface admits a normal-graph representation $\tilde{\sigma}_2(u,v) = \sigma_1(u,v) + h(u,v)\mathbf{N}_1(u,v)$ over $\Omega_0$. Then $h \not\equiv 0$, and for any sufficiently fine grid, the discrete normal energy satisfies
\begin{equation}
G_{\mathrm{grid}} > 0.
\label{eq:grid_positive}
\end{equation}
\end{proposition}

\begin{proof}
Firstly, evaluate the right action of the angular reparameterization $\varphi(u,v) = (u, v-\theta)$ on $\sigma_2(u,v) = \sigma(u, v+\theta)$ by pre-composition:
\[
\tilde{\sigma}_2(u, v) = \sigma_2(u, v - \theta) = \begin{pmatrix} f(u)\cos(v - \theta + \theta) \\ f(u)\sin(v - \theta + \theta) \\ g(u) \end{pmatrix} = \begin{pmatrix} f(u)\cos v \\ f(u)\sin v \\ g(u) \end{pmatrix} = \sigma_1(u, v).
\]
Alternatively, the left action of the axial rotation matrix $R_z(-\theta) \in \operatorname{SO}(3)$ yields:
\[
R_z(-\theta)\sigma_2(u,v) = \begin{pmatrix} \cos\theta & \sin\theta & 0 \\ -\sin\theta & \cos\theta & 0 \\ 0 & 0 & 1 \end{pmatrix} \begin{pmatrix} f(u)\cos(v+\theta) \\ f(u)\sin(v+\theta) \\ g(u) \end{pmatrix} = \begin{pmatrix} f(u)\cos(v+\theta - \theta) \\ f(u)\sin(v+\theta - \theta) \\ g(u) \end{pmatrix} = \sigma_1(u, v)
\]
by using standard trigonometric addition identities. Because both treatments yield $\tilde{\sigma}_2 = \sigma_1$, the pointwise difference vector vanishes, forcing the normal projection to be zero: 
\begin{equation}
h(u,v) = \langle \mathbf{0}, \mathbf{N}_1(u,v) \rangle = 0.
\end{equation}
Conversely, suppose $\sigma_1$ and $\sigma_2$ belong to distinct $\mathrm{SO}(3) \times \mathcal{G}$ orbits and $\tilde{\sigma}_2 = \sigma_1 + h\mathbf{N}_1$. If $h \equiv 0$, then $\tilde{\sigma}_2 = \sigma_1$, contradicting that the two surfaces lie in distinct orbits. Hence $h \not\equiv 0$ on $\Omega_0$.

Finally, regularity of $\sigma_1$ guarantees $f_1(u_i) > 0$ and $\sqrt{(f_1'(u_i))^2 + (g_1'(u_i))^2} > 0$ for all $i$, while $\Delta u_i > 0$ and $\Delta v = \frac{2\pi}{n} > 0$. Since every quadrature weight is strictly positive and $h_{ij}^2 \geq 0$ with $h_{ij} \neq 0$ at least at one grid node $(u_i, v_j)$ for a sufficiently fine discretization, the integrated grid energy satisfies
\[
G_{\mathrm{grid}} = \sum_{i=1}^{m-1} \sum_{j=1}^{n} h_{ij}^2 f_1(u_i)\sqrt{(f_1'(u_i))^2 + (g_1'(u_i))^2}\,\Delta u_i\,\Delta v > 0,
\]
which establishes~\eqref{eq:grid_positive}.
\end{proof}

\subsection{Geodesics and Alignment Symmetries}
A curve \begin{equation}
\alpha(t) = \sigma(u(t), v(t))
\label{eq:geodesic}
\end{equation}
on $S$ is a \emph{geodesic} if its acceleration vector $\alpha''(t)$ is everywhere parallel to the surface normal $\mathbf{N}$, i.e., its geodesic curvature vanishes~\cite{docarmo1976}.

\begin{figure}[ht]
    \centering
    \includegraphics[width=0.15\linewidth]{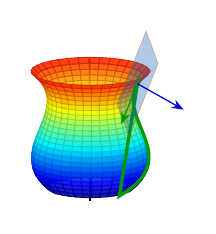}
    \caption{Inner product on the tangent plane to the rim of a surface of revolution and shortest geodesic path between boundary parallels.}
    \label{fig:9}
\end{figure}

\begin{theorem}~\cite{docarmo1976, pressley2010}
On a regular surface of revolution~\eqref{eq:rev_param} parameterized by arc length along its profile curve, the following properties hold:
\begin{enumerate}
    \item Any unit-speed geodesic~\eqref{eq:geodesic} satisfies
    \begin{equation}
    f\bigl(u(t)\bigr)\sin\theta(t) = C = \mathrm{constant},
    \label{eq:clairaut}
    \end{equation}
    where $\theta(t)$ is the angle between ${\alpha}'(t)$ and the meridian ($v = \mathrm{const}$) passing through $\alpha(t)$, and $f(u)$ is the radial distance from the axis of rotation.
    \item Every meridian ($v = \mathrm{const}$) is a geodesic.
    \item  A parallel circle ($u = u_0$) is a geodesic if and only if $f'(u_0) = 0$ (i.e., at a critical point of the radius function, such as the equator of a sphere or the neck of a catenoid) (see Figure~\ref{fig:9}).
\end{enumerate}
\end{theorem}

\begin{definition}~\cite{srivastava2016functional}
Let $\mathcal{F}$ denote the manifold of regular surfaces $\sigma : D \to \mathbb{R}^3$ with total surface area $\mathcal{A}(\sigma) > 0$. The \emph{preshape space} $\mathcal{C} \subset \mathcal{F}$ is the unit-area submanifold
\begin{equation}\label{eq:preshape_space}
\mathcal{C} = \{\sigma \in \mathcal{F} \mid \mathcal{A}(\sigma) = 1\}.
\end{equation}
For a surface of revolution~\eqref{eq:rev_param} over $D = [a, b] \times [0, 2\pi)$, setting the total surface area equal to $1$ gives
\begin{equation}\label{eq:area_constraint}
\mathcal{A}(\sigma) = 2\pi \int_{a}^{b }f(u)\sqrt{(f'(u))^2 + (g'(u))^2}\,du = 1,
\end{equation}
which simplifies to $2\pi \int_{a}^{b} f(u)\,du = 1$ when the profile curve \eqref{eq:arclength} is parameterized by arc length.
\end{definition}

\subsection{Metric and Distance on the Preshape Space}

\begin{definition}~\cite{Bauer2011,hartman2023elastic, Jermyn2012,srivastava2016functional}
Given a reparameterization-invariant weak Riemannian metric $g_{\mathcal{F}}$ on $\mathcal{F}$ (such as the SRNF or a second-order Sobolev metric), restricting $g_{\mathcal{F}}$ to the tangent space $T_\sigma\mathcal{C} = \{h \in T_\sigma\mathcal{F} \mid d\mathcal{A}_\sigma(h) = 0\}$ defines the induced \emph{preshape metric} $g_{\mathcal{C}}$ and \emph{geodesic distance}
\begin{equation}\label{eq:geodesic_dist}
d_{\mathcal{C}}(\sigma_1, \sigma_2) = \inf \int_0^1 \sqrt{g_{\mathcal{C}}(\alpha'(t), \alpha'(t))}\,dt,
\end{equation}
where the infimum ranges over all piecewise smooth paths $\alpha : [0, 1] \to \mathcal{C}$ satisfying $\alpha(0) = \sigma_1$ and $\alpha(1) = \sigma_2$.
\end{definition}

\subsection{Quotient Shape Space}

\begin{definition}~\cite{tumpach2016gaugeinvariant}
Let $\mathcal{F}_{\mathrm{rev}} \subset \mathcal{F}$ denote the space of parameterized surfaces of revolution and $\mathcal{G}$ the admissible gauge group of symmetry-preserving reparameterizations. The \emph{quotient shape space} is the orbit space $\mathcal{S}_{\mathrm{rev}} = \mathcal{F}_{\mathrm{rev}}/\mathcal{G}$, with equivalence classes $[\sigma] = \{\sigma \circ \varphi \mid \varphi \in \mathcal{G}\}$.
\end{definition}

\begin{theorem}~\cite{Bauer2011, Jermyn2017,kurtek2013landmark}
Let $g_{\mathcal{F}}$ be a $\mathcal{G}$-invariant Riemannian metric on $\mathcal{F}_{\mathrm{rev}}$ for which the vertical tangent bundle $\ker(d\pi)$ admits a smooth $g_{\mathcal{F}}$-orthogonal complement. Away from singular orbits, $g_{\mathcal{F}}$ descends to a well-defined, non-degenerate Riemannian metric $g_{\mathcal{S}}$ on $\mathcal{S}_{\mathrm{rev}}$ once vertical gauge directions $\ker(d\pi)$ are quotiented out.
\end{theorem}

\subsection{Relation to Full Shape Space}

\begin{definition}~\cite{caglioti2002shape,Jermyn2012, pressley2010, spivak1999comprehensive,srivastava2016functional}
Quotienting $\mathcal{C}$ by ambient rigid rotations $\mathrm{SO}(3)$ and domain diffeomorphisms $\mathcal{D}(D) = \operatorname{Diff}^+(D)$ under the joint action $(A, \varphi) \cdot \sigma = A \circ \sigma \circ \varphi$ yields the \emph{shape space}:
\begin{equation}
\mathcal{S} = \mathcal{C} \,/\, \big(\operatorname{SO}(3) \times \mathcal{D}(D)\big).
\label{eq:full_shape_space}
\end{equation}
\end{definition}

\begin{proposition}
For a surface of revolution parameterized over $[a, b] \times S^1$, constant angular shifts $\varphi_\theta(u, v) = (u, v + \theta)$ for $\theta \in \mathbb{R}/2\pi\mathbb{Z}$ form a 1D compact abelian Lie subgroup isomorphic to $\operatorname{SO}(2) \subset \mathcal{D}(D)$ satisfying:
\begin{equation}
(\sigma \circ \varphi_\theta)(u, v) = R_z(\theta)\sigma(u, v).
\label{eq:azimuthal_equivariance}
\end{equation}
\end{proposition}

\begin{proof}
Let $\mathcal{G}_{\theta} = \{ \varphi_\theta(u,v) = (u, v + \theta) \mid \theta \in \mathbb{R}/2\pi\mathbb{Z} \}$ be the set of constant coordinate shifts on the parameter domain $D$. Composition satisfies $(\varphi_\theta \circ \varphi_\psi)(u, v) = (u, v + \psi + \theta) = \varphi_{\theta + \psi}(u, v)$. Inheriting the properties of addition modulo $2\pi$, $\mathcal{G}_{\theta}$ forms an abelian group with identity $\varphi_0$ and smooth inverses $\varphi_{-\theta}$. Since the parameter maps continuously over the unit circle, $\mathcal{G}_{\theta}$ is a 1D compact abelian Lie subgroup of the domain diffeomorphism group $\mathcal{D}(D)$.

To establish the equivariance condition, evaluate the right action of $\varphi_\theta$ on the immersion vector $\sigma$:
\[
(\sigma \circ \varphi_\theta)(u, v) = \sigma(u, v + \theta) = \begin{pmatrix} f(u)\cos(v + \theta) \\ f(u)\sin(v + \theta) \\ g(u) \end{pmatrix} = \begin{pmatrix} f(u)(\cos v\cos\theta - \sin v\sin\theta) \\ f(u)(\sin v\cos\theta + \cos v\sin\theta) \\ g(u) \end{pmatrix},
\]
where the last step applies standard trigonometric addition identities.\\ Conversely, expanding the left action of the axial rotation matrix $R_z(\theta) \in \operatorname{SO}(3)$ on the baseline immersion yields:
\[
R_z(\theta)\sigma(u, v) = \begin{pmatrix} \cos\theta & -\sin\theta & 0 \\ \sin\theta & \cos\theta & 0 \\ 0 & 0 & 1 \end{pmatrix} \begin{pmatrix} f(u)\cos v \\ f(u)\sin v \\ g(u) \end{pmatrix} = \begin{pmatrix} f(u)(\cos v\cos\theta - \sin v\sin\theta) \\ f(u)(\cos v\sin\theta + \sin v\cos\theta) \\ g(u) \end{pmatrix}.
\]
Component-wise comparison shows both derivations match identically, proving $(\sigma \circ \varphi_\theta)(u, v) = R_z(\theta)\sigma(u, v)$.
\end{proof}

\section{Gauge Transformation and Degenerate Metric}

\subsection{Deformation Fields and Tangential Degeneracy}
\begin{figure}[ht]
    \centering
    \includegraphics[width=0.52\linewidth]{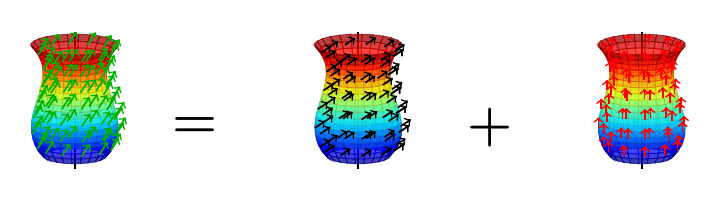}
    \caption{Orthogonal decomposition of a deformation vector field on a surface of revolution (green) into its normal component (black) and tangential component (red).}
    \label{fig:10}
\end{figure}

Let $\sigma_t$ be a smooth one-parameter family of surfaces of revolution. Its instantaneous velocity field $V = \partial_t \sigma_t$ decomposes orthogonally into tangential and normal parts:
\begin{equation}
V = V^{\top} + h\mathbf{N} = (\alpha\sigma_u + \beta\sigma_v) + h\mathbf{N},
\label{eq:vel_decomp}
\end{equation}
where $h = \langle V, \mathbf{N} \rangle$ isolates the normal variation (see Figure~\ref{fig:10}).

Under a time-dependent axisymmetric angular reparameterization $v \mapsto v + \phi(t)$, differentiating $\tilde{\sigma}_t(u, v) = \sigma_t\bigl(u, v + \phi(t)\bigr)$ with respect to $t$ adds a uniform azimuthal tangential component $\phi'(t)\sigma_v$.

\begin{theorem}
A time-dependent symmetry-preserving reparameterization $\tilde{\sigma}_t(u,v) = \sigma_t(\gamma(t,u), v + \phi(t))$ alters coordinate labels while preserving the axisymmetric parameterization structure. For a pure angular phase shift $\tilde{\sigma}_t(u,v) = \sigma_t(u, v + \phi(t))$ where $\gamma(t,u) = u$, define the time-dependent domain diffeomorphism $\varphi_t(u,v) = (u, v + \phi(t))$. Then the transformed velocity field satisfies
\begin{equation}
\tilde{V}(u,v) = V(\varphi_t(u,v)) + \phi'(t)\,\sigma_v(\varphi_t(u,v)). \label{eq:vel_gauge}
\end{equation}
Since $\sigma_v \in T_{\sigma}S$, the tangential gauge shift acts strictly along the tangent bundle and leaves the geometric normal deformation invariant up to reparameterization:
\begin{equation}
\tilde{h} = \langle \tilde{V}, \tilde{\mathbf{N}} \rangle = h \circ \varphi_t.
\end{equation}
\end{theorem}
\begin{proof}
Let $\tilde{v} = v + \phi(t)$ so that $\varphi_t(u,v) = (u, \tilde{v})$ and $\tilde{\sigma}_t(u,v) = \sigma_t(u, \tilde{v})$.
Differentiating $\tilde{\sigma}_t(u,v) = \sigma_t(u, v + \phi(t))$ with respect to $t$ via the chain rule yields
\begin{align}
\tilde{V}(u,v) &= \frac{\partial}{\partial t}\bigl[\sigma_t(u, v + \phi(t))\bigr] \nonumber \\
&= V(u, \tilde{v}) + \phi'(t)\,\sigma_v(u, \tilde{v}) \nonumber \\
&= V\bigl(\varphi_t(u,v)\bigr) + \phi'(t)\,\sigma_v\bigl(\varphi_t(u,v)\bigr),
\end{align}
which establishes~\eqref{eq:vel_gauge}.
Differentiating $\tilde{\sigma}_t(u,v) = \sigma_t(u, \tilde{v})$ with respect to $u$ and $v$ gives $\tilde{\sigma}_u(u,v) = \sigma_u(u, \tilde{v})$ and $\tilde{\sigma}_v(u,v) = \sigma_v(u, \tilde{v})$. Since $\varphi_t$ is orientation-preserving ($\det D\varphi_t = 1 > 0$), normalizing $\tilde{\sigma}_u \times \tilde{\sigma}_v$ gives
\begin{equation}
\tilde{\mathbf{N}}(u,v) = \mathbf{N}(u, \tilde{v}).
\end{equation}
Taking the inner product of $\tilde{V}(u,v)$ with $\tilde{\mathbf{N}}(u,v)$ and using $\sigma_v(u, \tilde{v}) \perp \mathbf{N}(u, \tilde{v})$ yields
\begin{align}
\tilde{h}(u,v) &= \langle \tilde{V}(u,v), \tilde{\mathbf{N}}(u,v) \rangle \nonumber \\
&= \langle V(u, \tilde{v}), \mathbf{N}(u, \tilde{v}) \rangle + \phi'(t)\,\langle \sigma_v(u, \tilde{v}), \mathbf{N}(u, \tilde{v}) \rangle \nonumber \\
&= h(u, \tilde{v}) + 0 = (h \circ \varphi_t)(u,v),
\end{align}
confirming that the normal deformation component is invariant up to the domain reparameterization $\varphi_t$ (see Figure~11).
\end{proof}

\begin{figure}[ht]
    \centering
    \includegraphics[width=0.45\linewidth]{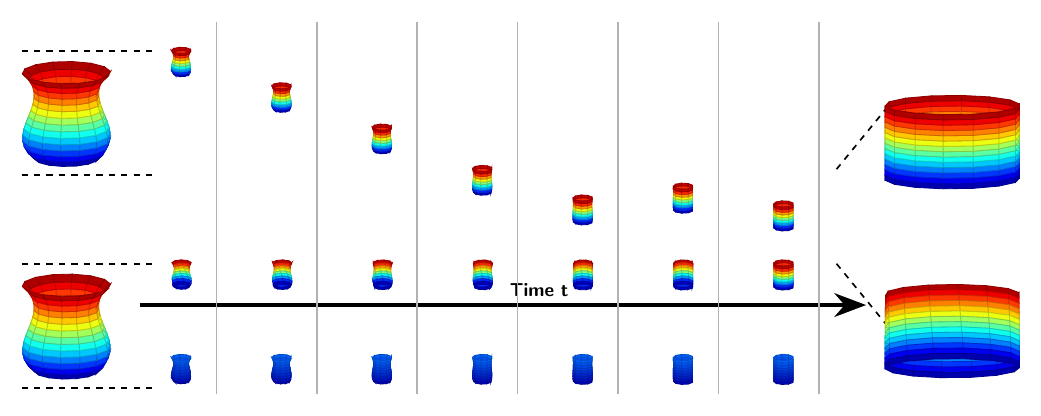}
    \caption{Two paths in preshape space tracing the same sequence of geometric shapes with different parameterizations of the corresponding surfaces of revolution.}
    \label{fig:11}
\end{figure}

\subsection{Global Alignment and Moment Simplification}

\subsubsection{Scaling and Translational Centering}
To compare shapes up to global nuisance transformations~\cite{srivastava2016functional}, a closed surface $S \subset \mathbb{R}^3$ enclosing a compact region $\Omega$ of volume $\operatorname{Vol}(\Omega) > 0$ is normalized in scale using $S \mapsto \operatorname{Vol}(\Omega)^{-1/3}S$ and centered at its centroid.\\
In discrete computational settings, a surface of revolution $S \subset \mathbb{R}^3$ is approximated by a triangulated mesh constructed over an $m \times n$ meridional--angular grid of vertices $P_{ij} = \sigma(u_i, v_j)$. Subdividing each quadrilateral cell into two consistently oriented triangles forms a piecewise-linear surface preserving the axisymmetric topology (see Figure~5). Using this mesh, the enclosed volume $\mathrm{Vol}(\Omega)$, centroid $\mathbf{C}$, and second-moment tensor $M$ are computed exactly by summing polynomial values over oriented tetrahedra spanned by each triangle and the origin (see Figure~12).
\begin{figure}[ht]
    \centering
    \includegraphics[width=0.15\linewidth]{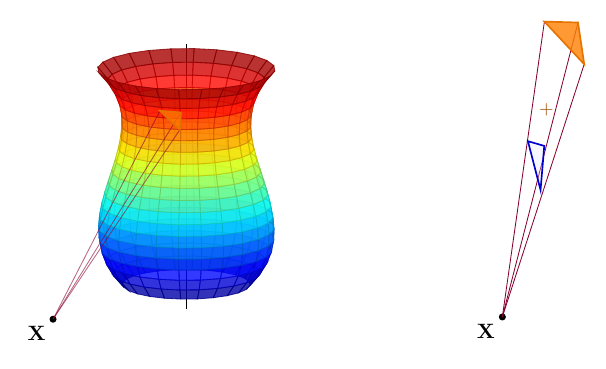}
    \caption{Discrete volume and surface integration over a triangulated surface of revolution.}
    \label{fig:12}
\end{figure}

\begin{definition}~\cite{tumpach2016gaugeinvariant}
The \emph{center of mass} $\mathbf{C} \in \mathbb{R}^3$ of a compact region $\Omega \subset \mathbb{R}^3$ of volume $\operatorname{Vol}(\Omega)$ is defined by
\begin{equation}
\mathbf{C} = \frac{1}{\operatorname{Vol}(\Omega)} \int_{\Omega} (x, y, z)^{\top} \, dV,
\label{eq:centroid}
\end{equation}
and translational centering shifts the region to $\widetilde{\Omega} = \Omega - \mathbf{C}$. For the centered region \(\tilde{\Omega}\), the symmetric $3 \times 3$ \emph{second-moment matrix} is
\begin{equation}
M = \int_{\tilde{\Omega}} \begin{pmatrix} 
x^2 & xy & xz \\ 
xy & y^2 & yz \\ 
xz & yz & z^2 
\end{pmatrix} dV.
\label{eq:moment_tensor}
\end{equation}
In general, the orthonormal eigenvectors of $M$ define a triaxial approximating ellipsoid used to align the surface with the coordinate axes.
\end{definition}

\begin{proposition}
Let $\widetilde{\Omega} = \Omega - \mathbf{C}$ be a centered compact solid of revolution aligned with the $z$-axis whose closed boundary $\partial\widetilde{\Omega}$ is generated by rotating a counter-clockwise oriented profile curve~\eqref{eq:arclength}, $u \in [a, b]$, around the $z$-axis. Due to rotational symmetry, all off-diagonal product moments vanish and the two transverse moments coincide, reducing the second-moment tensor $M$ to the diagonal form
\begin{equation}
M = \mathrm{diag}(I_{\mathrm{trans}},\, I_{\mathrm{trans}},\, I_{\mathrm{axial}}),
\end{equation}
where
\begin{equation}
I_{\mathrm{trans}} = \frac{\pi}{4}\int_{a}^{b} (f(u))^4 g'(u)\,du, \qquad 
I_{\mathrm{axial}} = \pi\int_{a}^{b} \bigl(g(u) - z_c\bigr)^2 (f(u))^2 g'(u)\,du.
\end{equation}
Furthermore, provided $I_{\mathrm{trans}} \neq I_{\mathrm{axial}}$ (excluding isotropic shapes such as a sphere), the $z$-axis is uniquely identified up to sign ($\pm z$) as the eigenspace corresponding to $I_{\mathrm{axial}}$. Once this polar orientation is fixed, aligning two centered surfaces of revolution reduces from a 3D search over $\mathrm{SO}(3)$ to a 1D angular shift $v \mapsto v + \theta_0$ along $\mathrm{SO}(2)$.
\end{proposition}

\begin{proof}
We pass to cylindrical coordinates $(r, v, z)$ with $x = r\cos v$, $y = r\sin v$, and $\tilde{z} = z - z_c$. Integrating with respect to $v$ over $[0, 2\pi)$ immediately makes all off-diagonal entries of $M$ vanish, since
\[
\int_0^{2\pi} \cos v\sin v\,dv = \int_0^{2\pi} \cos v\,dv = \int_0^{2\pi} \sin v\,dv = 0.
\]
Similarly, because $\int_0^{2\pi} \cos^2 v\,dv = \int_0^{2\pi} \sin^2 v\,dv = \pi$, the two transverse moments are equal, giving $M_{xx} = M_{yy} = I_{\mathrm{trans}}$.

To express the diagonal entries as 1D profile integrals, recall that the outward area normal element on $\partial\widetilde{\Omega}$ is $\mathbf{N}\,dA = \bigl(f(u)g'(u)\cos v,\, f(u)g'(u)\sin v,\, -f(u)f'(u)\bigr)\,du\,dv$. Consider the two auxiliary vector fields
\[
\mathbf{F}_{\mathrm{trans}} = \frac{1}{8}\bigl(x(x^2+y^2),\, y(x^2+y^2),\, 0\bigr) \quad \text{and} \quad \mathbf{F}_{\mathrm{axial}} = \left(0,\, 0,\, \frac{1}{3}\tilde{z}^3\right),
\]
whose divergences are $\nabla\cdot\mathbf{F}_{\mathrm{trans}} = \frac{1}{2}(x^2+y^2)$ and $\nabla\cdot\mathbf{F}_{\mathrm{axial}} = \tilde{z}^2$, respectively. Applying the Divergence Theorem~\cite{docarmo1976} to $\mathbf{F}_{\mathrm{trans}}$ directly gives
\[
I_{\mathrm{trans}} = \int_0^{2\pi}\!\!\int_a^b \frac{1}{8}(f(u))^4 g'(u)\,du\,dv = \frac{\pi}{4}\int_a^b (f(u))^4 g'(u)\,du.
\]
Applying the Divergence Theorem to $\mathbf{F}_{\mathrm{axial}}$ yields
\[
I_{\mathrm{axial}} = -\frac{2\pi}{3}\int_a^b \bigl(g(u)-z_c\bigr)^3 f(u)f'(u)\,du = \pi\int_a^b \bigl(g(u)-z_c\bigr)^2 (f(u))^2 g'(u)\,du,
\]
where the second equality follows from integration by parts, with the boundary terms vanishing because $f(a)=f(b)=0$ in the genus-0 case and $c(a)=c(b)$ in the closed genus-1 case.

Finally, when $I_{\mathrm{trans}} \neq I_{\mathrm{axial}}$, the eigenspace of $I_{\mathrm{axial}}$ is one-dimensional and uniquely determines the $z$-axis. Any rigid rotation $A \in \mathrm{SO}(3)$ that preserves this oriented axis can act only within the horizontal $xy$-plane as a planar rotation $R_z(\theta_0) \in \mathrm{SO}(2)$, which corresponds to the 1D azimuthal shift $v \mapsto v + \theta_0$.
\end{proof}

\subsection{Gauge-Invariant Degenerate Metric and 1D Collapse}

\begin{definition}~\cite{tumpach2016gauge, tumpach2016gaugeinvariant}
For perturbation fields $V_i = V_i^{\top} + h_i \mathbf{N}$ ($i = 1, 2$) along a regular surface $S \subset \mathbb{R}^3$ with induced area element $dA$, the \emph{gauge-invariant degenerate Riemannian metric} $G_\sigma^{\mathrm{GI}}$ is defined by
\begin{equation}
G_\sigma^{\mathrm{GI}}(V_1, V_2) = \int_S \langle V_1, \mathbf{N} \rangle \langle V_2, \mathbf{N} \rangle \, dA = \int_S h_1 h_2 \, dA.
\label{eq:GI_metric}
\end{equation}
\end{definition}

\begin{theorem}
The kernel of $G_\sigma^{\mathrm{GI}}$ consists precisely of all tangential vector fields on $S$. Specifically, for any purely tangential variation $V^{\top} = a\sigma_u + b\sigma_v$, we have $\langle V^{\top}, \mathbf{N} \rangle = 0$ and therefore
\begin{equation}
G_\sigma^{\mathrm{GI}}(V^{\top}, V^{\top}) = 0.
\label{eq:kernel_metric}
\end{equation}
Hence, infinitesimal reparameterization (gauge) directions are assigned zero length~\cite{su2019shape}.
\end{theorem}
\begin{proof}
Decompose any smooth (or continuous) perturbation field orthogonally into tangential and normal parts as $V = V^\top + h\mathbf{N}$, where $V^\top \in T_\sigma S$ (written locally as $V^\top = a\sigma_u + b\sigma_v$ away from polar singularities) and $h = \langle V, \mathbf{N}\rangle$. By definition of the gauge-invariant metric,
\[
G_\sigma^{\mathrm{GI}}(V, V) = \int_S \langle V, \mathbf{N}\rangle^2 \, dA = \int_S h^2 \, dA.
\]
If $V = V^\top$ is purely tangential, then $h = \langle V^\top, \mathbf{N}\rangle = 0$ everywhere on $S$, so $G_\sigma^{\mathrm{GI}}(V^\top, V^\top) = 0$. Conversely, since $h^2 \geq 0$ is continuous and the area element $dA$ is strictly positive on regular points of $S$, $G_\sigma^{\mathrm{GI}}(V, V) = 0$ forces $h = 0$ identically, meaning $V = V^\top \in T_\sigma S$.
\end{proof}

\begin{theorem}
For an arc-length parameterized surface of revolution $\sigma(u, v)$ over $I \times [0, 2\pi)$ with $I = [a, b]$ and area element $dA = f(u)\,du\,dv$, the 2D gauge-invariant metric~\eqref{eq:GI_metric} collapses under axisymmetric perturbations ($h_i = h_i(u)$) to a 1D weighted $L^2$ inner product along the generating profile curve:
\begin{equation}
G_{\sigma_{\mathrm{rev}}}^{\mathrm{GI}}(V_1, V_2) = \int_a^b \int_0^{2\pi} h_1(u)h_2(u)f(u)\,dv\,du = 2\pi \int_a^b h_1(u)h_2(u)f(u)\,du.
\label{eq:1d_collapse}
\end{equation}
Consequently, shape distance computation reduces from 2D surface matching to 1D curve registration~\cite{mio2007shape,srivastava2011shape}.
\end{theorem}

\begin{proof}
Substituting the area element $dA = f(u)\,du\,dv$ and the axisymmetric normal components $\langle V_i, \mathbf{N} \rangle = h_i(u)$ ($i = 1, 2$) into the gauge-invariant metric~\eqref{eq:GI_metric} gives
\[
G_{\sigma_{\mathrm{rev}}}^{\mathrm{GI}}(V_1, V_2) = \int_a^b \int_0^{2\pi} h_1(u)h_2(u)f(u)\,dv\,du.
\]
Because the integrand depends only on $u$, the inner integral over $v \in [0, 2\pi)$ evaluates directly to $2\pi$, yielding~\eqref{eq:1d_collapse}. This reduces the 2D surface inner product to a 1D $f(u)$-weighted $L^2$ inner product along the profile curve.
\end{proof}

\section{Illustrative Classical Geometries}

In the classical examples below, we adopt standard angular and height coordinates ($u \in [0, \pi]$ for the sphere, $u \in [0, H]$ for the finite cylinder with boundary rims, and $u \in [0, 2\pi)$ for the torus) for analytical clarity. Where the profile speed $s'(u) = \sqrt{(f'(u))^2 + (g'(u))^2}$ differs from unity (namely $s'(u) = R$ for the sphere and $s'(u) = r$ for the torus), the unit-speed formulas in Sections 2, 4, and 6 apply immediately upon rescaling the meridional parameter using $\tilde{u} = s(u)$.

\subsection{Sphere}
For a sphere of radius $R > 0$, choosing the counter-clockwise profile orientation from the south pole to the north pole gives
\[
f(u) = R \sin u, \quad g(u) = -R \cos u, \quad 0 \leq u \leq \pi.
\]
Under this convention, Equation~(6) directly yields the outward-pointing unit normal $\mathbf{N}(u, v) = (\sin u \cos v, \sin u \sin v, \cos u)$. 
\paragraph{Remark:} If instead $g(u) = R\cos u$ is used, the profile runs clockwise and Equation~(6) points inward.\\

\begin{figure}[ht]
    \centering
    \includegraphics[width=0.8\linewidth]{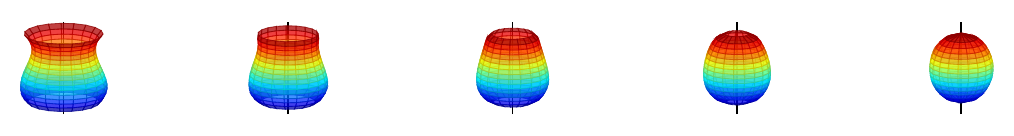}
    \caption{Deformation path of an axisymmetric vase-like shape morphing into a perfect sphere (right).}
    \label{fig:13}
\end{figure}

Thus, the parameterization is
\begin{equation}
\sigma(u, v) = \bigl(R \sin u \cos v, \, R \sin u \sin v, \, -R \cos u\bigr), \quad v \in [0, 2\pi),
\end{equation}
with first fundamental form $g = R^2 \, du^2 + R^2 \sin^2 u \, dv^2$ and surface area element $dA = R^2 \sin u \, du \, dv$. For a perturbation field $V = a \sigma_u + b \sigma_v + h \mathbf{N}$, the gauge-invariant metric~\eqref{eq:GI_metric} reduces to
\begin{equation}
G_\sigma^{\mathrm{GI}}(V, V) = \int_{0}^{\pi} \int_{0}^{2\pi} h(u, v)^2 R^2 \sin u \, du \, dv.
\label{eq:sphere_metric}
\end{equation}
Because $G_\sigma^{\mathrm{GI}}(V, V) \ge 0$, the metric is positive semi-definite on $T_\sigma \mathcal{F}$. If $V = c \sigma_v$, then $h = \langle V, \mathbf{N} \rangle = 0$ and $G_\sigma^{\mathrm{GI}}(V, V) = 0$, confirming that azimuthal shifts are pure gauge directions. By contrast, a radial perturbation $R \mapsto R + \delta R$ yields $h = \delta R \neq 0$, representing a genuine normal shape deformation (see Figure~\ref{fig:13}).\\

In applications, a spherical component is modeled by $f(u) = R \sin u$. If two measurements differ only by spatial orientation or angular grid origin, their grids align with zero normal residual; if their radii differ, the remaining normal displacement is strictly nonzero.

\subsection{Cylinder}
\begin{figure}[ht]
    \centering
    \includegraphics[width=0.7\linewidth]{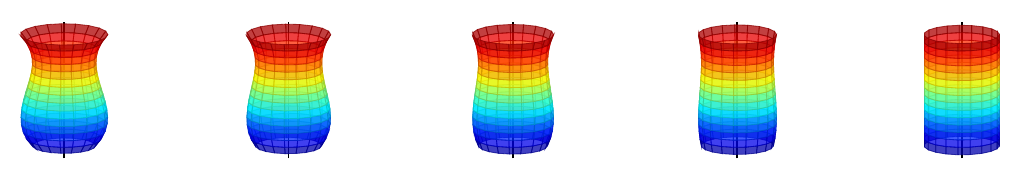}
    \caption{Deformation path of an axisymmetric vase-like shape morphing into a right circular cylinder (right).}
    \label{fig:14}
\end{figure}

For a right circular cylinder of radius $R > 0$ and height $H > 0$, the profile functions are $f(u) = R$ and $g(u) = u$ ($0 \le u \le H$), yielding
\[
\sigma(u, v) = \bigl(R \cos v, \, R \sin v, \, u\bigr), \quad v \in [0, 2\pi),
\]
with induced metric $g = du^2 + R^2 \, dv^2$ and area element $dA = R \, du \, dv$. For $V = V^{\top} + h\mathbf{N}$, the gauge-invariant metric becomes
\begin{equation}
G_\sigma^{\mathrm{GI}}(V, V) = \int_{0}^{H} \int_{0}^{2\pi} h(u,v)^2 R \, du \, dv.
\label{eq:cylinder_metric}
\end{equation}
Shifting the angular coordinate $v \mapsto v + \theta_0$ moves points along parallels without changing the geometric cylinder ($\sigma_v \in \ker G_\sigma^{\mathrm{GI}}$), whereas a radial perturbation $R \mapsto R + \delta R$ produces a nonvanishing normal deformation (see Figure~\ref{fig:14}).

\subsection{Torus}
\begin{figure}[ht]
    \centering
    \includegraphics[width=0.9\linewidth]{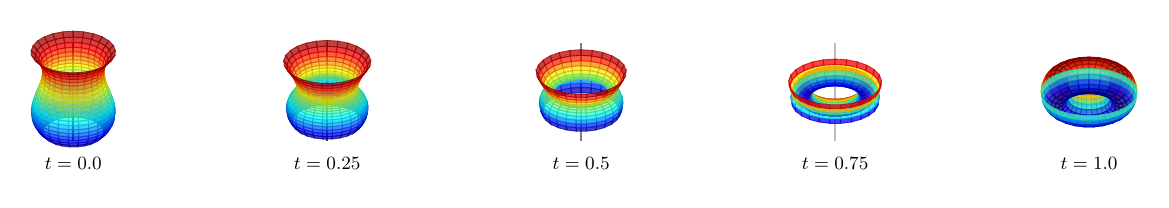}
    \caption{Time-indexed snapshots ($t=0.0$ to $t=1.0$) of a geodesic deformation path flattening into a toroidal ring structure.}
    \label{fig:15}
\end{figure}

A torus with major radius $R$ and minor radius $r$ ($R > r > 0$) is parameterized over $(u, v) \in [0, 2\pi)^2$ by
\begin{equation}
\sigma(u,v) = \bigl((R + r\cos u)\cos v, \, (R + r\cos u)\sin v, \, r\sin u\bigr),
\label{eq:torus_param}
\end{equation}
with induced metric $g = r^2 \, du^2 + (R + r\cos u)^2 \, dv^2$ and surface area element
\begin{equation}
dA = r(R + r\cos u)\,du\,dv.
\label{eq:torus_area}
\end{equation}
The gauge-invariant metric for $V = V^{\top} + h\mathbf{N}$ takes the form
\begin{equation}
G_\sigma^{\mathrm{GI}}(V, V) = \int_{0}^{2\pi} \int_{0}^{2\pi} h(u,v)^2 r(R + r\cos u) \, du \, dv.
\label{eq:torus_metric}
\end{equation}
Here, $u$ parameterizes the poloidal cross-section and $v$ parameterizes the toroidal revolution around the $z$-axis (see Figure~\ref{fig:15}). Both angular coordinates are aligned prior to evaluating normal deformations.

\section{Curvature Formulations and Higher-Order Elastic Metrics}

\begin{theorem}~\cite{pressley2010} 
On an arc-length parameterized surface of revolution~\eqref{eq:rev_param}, the meridians ($v = \mathrm{const}$) and parallels ($u = \mathrm{const}$) form an orthogonal net of lines of curvature. The meridional and transverse principal curvatures are
\begin{equation}
\kappa_1 = \kappa_u = f'(u)g''(u) - f''(u)g'(u), \qquad \kappa_2 = \kappa_v = \frac{g'(u)}{f(u)}.
\label{eq:principal_curv}
\end{equation}
Consequently, the Gaussian curvature $K = \kappa_1 \kappa_2$ and mean curvature $H = \frac{1}{2}(\kappa_1 + \kappa_2)$ simplify to
\begin{equation}
K = -\frac{f''(u)}{f(u)}, \qquad H = \frac{1}{2}\left(f'(u)g''(u) - f''(u)g'(u) + \frac{g'(u)}{f(u)}\right),
\label{eq:gauss_mean}
\end{equation}
where $H = \frac{-f(u)f''(u) + (g'(u))^2}{2f(u)g'(u)}$ whenever $g'(u) \neq 0$.
\end{theorem}

\subsection{Simplification of the Full Elastic Metric}

\begin{definition}~\cite{hartman2023elastic, tumpach2016gaugeinvariant}
For normal perturbations $h_1, h_2$ along a surface $S \subset \mathbb{R}^3$ with elastic weights $\mu, \lambda, c > 0$, Tumpach's general second-order gauge-invariant elastic Riemannian metric is given by 
\begin{equation}
\langle\langle h_1, h_2 \rangle\rangle_S = \int_S \Big[ h_1 h_2 K_{\mathrm{elastic}} + c\,\delta \mathbf{N}_1 \cdot \delta \mathbf{N}_2 \Big]\,dA,
\label{elastic}
\end{equation}
where $K_{\mathrm{elastic}} = 2\mu(\kappa_1 - \kappa_2)^2 + 2(\lambda + \mu)(\kappa_1 + \kappa_2)^2$ and $\delta \mathbf{N}_i$ denotes the first-order variation of the unit normal field.
\end{definition}

\begin{proposition}
Under continuous azimuthal symmetry, integrating the 2D surface area element $dA = f(u)\sqrt{(f')^2 + (g')^2}\,du\,dv$ over $v \in [0, 2\pi)$ yields the reduced 1D area element $2\pi f(u)\sqrt{(f')^2 + (g')^2}\,du$. Under this setting, each constituent of the general second-order gauge-invariant elastic metric reduces to a 1D integral operating strictly along the generating profile curve:
\begin{itemize}
    \item \textbf{Deviatoric Shear Term $(\kappa_1 - \kappa_2)^2$:} Quantifies localized deviations from umbilic sphericity, isolating longitudinal stretching relative to radial scaling.
    \item \textbf{Mean Curvature Term $(\kappa_1 + \kappa_2)^2$:} Governs isotropic surface area changes via the 1D profile area integral $2\pi \int f(u)\sqrt{(f')^2 + (g')^2}\,du$.
    \item \textbf{Bending Term ($\delta \mathbf{N}_1 \cdot \delta \mathbf{N}_2$):} Constrains normal-field rotations strictly to the 2D $(x, z)$-plane of the generating profile curve.
\end{itemize}
\end{proposition}
\begin{proof}
Under the arc-length condition $(f')^2 + (g')^2 = 1$, the surface area element reduces to $dA = f(u)\,du\,dv$. Because the principal curvatures $\kappa_1 = \kappa_u$ and $\kappa_2 = \kappa_v$ as well as the axisymmetric perturbations $h_i = h_i(u)$ depend only on $u$, integrating out $v \in [0, 2\pi)$ immediately reduces the shear and mean curvature terms in Eq.~\eqref{elastic} to
\[
2\pi \int_{a}^{b} h_1(u)h_2(u)\Big[ 2\mu(\kappa_u - \kappa_v)^2 + 2(\lambda + \mu)(\kappa_u + \kappa_v)^2 \Big] f(u)\,du.
\]

For the bending term, since $\partial_v h_i = 0$ and $E = 1$, the surface gradient simplifies to $\delta \mathbf{N}_i = -\nabla_S h_i = -h_i'(u)\sigma_u$, confining normal variations to the meridional plane. Using $\langle \sigma_u, \sigma_u \rangle = 1$ and integrating over $v \in [0, 2\pi)$ yields $2\pi c \int_{a}^{b} h_1'(u)h_2'(u)f(u)\,du$.
\end{proof}

While contemporary computer vision tracks geometric shapes via elastic metrics, the classical mathematical foundations of bendings, rigidity, and smooth deformations of surfaces of revolution are anchored in the extensive rigidity theorems of Ivanova-Karatopraklieva and Sabitov~\cite{ivanova1994bending1, ivanova1995bendingru,ivanova2001bending}.

\subsection{Topological Extension to Genus-1 Surfaces}
Extending this framework to genus-$1$ toroidal surfaces alters the boundary conditions on the generating curve~\eqref{eq:arclength} for $u \in [{a}, {b}]$. Topologically, a torus of revolution is the product manifold $S^1 \times S^1$~\cite{docarmo1976}, requiring two structural conditions:
\begin{enumerate}
    \item \textbf{Closure Condition:} The profile curve forms a smooth closed loop satisfying $c(a) = c(b)$ with matching derivatives.
    \item \textbf{Axis-Avoidance Condition:} The profile curve remains strictly separated from the axis of rotation, i.e., $f(u) > 0$ for all $u \in [a, b]$.
\end{enumerate}

\begin{theorem}
Unlike genus-$0$ surfaces where $\kappa_2 = g'(u)/f(u)$ encounters coordinate singularities at the poles ($f(u) \to 0$), the axis-avoidance condition $f(u) > 0$ ensures bounded curvatures and uniform numerical stability across the entire genus-$1$ manifold.
Moreover, the full 2D torus diffeomorphism group $\mathrm{Diff}^+(T^2)$ reduces under preservation of the orthogonal meridional--parallel coordinate net and uniform azimuthal parameterization to the subgroup
\begin{equation}
\mathcal{G}_{\mathrm{genus\text{-}1}} = \mathrm{Diff}^+(S^1) \times \mathrm{SO}(2),
\end{equation}
so that modulo global $\mathrm{SO}(2)$ rotations, geodesic shape matching reduces to 1D periodic curve registration over $\mathrm{Diff}^+(S^1)$.
\end{theorem}

\begin{proof}
Any orientation-preserving diffeomorphism $\varphi \in \mathrm{Diff}^+(T^2)$ that preserves the meridional--parallel foliation maps parallels to parallels and meridians to meridians, splitting into $\varphi(u, v) = \bigl(\gamma_1(u),\, \gamma_2(v)\bigr)$ with $\gamma_1, \gamma_2 \in \mathrm{Diff}^+(S^1)$. Requiring $\varphi$ to also preserve the uniform azimuthal speed condition $\|\sigma_v\| = f(u)$ forces $|\gamma_2'(v)| = 1$, which implies $\gamma_2(v) = v + \theta_0 \pmod{2\pi}$ for a constant $\theta_0 \in \mathrm{SO}(2)$. Thus, $\mathcal{G}_{\mathrm{genus\text{-}1}} = \mathrm{Diff}^+(S^1) \times \mathrm{SO}(2)$.
\end{proof}

\section{Conclusion}
In this paper, we extended Tumpach's gauge-invariant degenerate Riemannian metric framework to the class of surfaces of revolution. By decomposing surface deformations into orthogonal tangential and normal parts, we showed that tangential reparameterizations carry zero length under the metric, while genuine perpendicular shape changes are preserved. Using a meridional--angular coordinate grid, we connected the continuous theory to discrete surface registration and separated grid sampling shifts from true geometric deformations. Finally, taking advantage of rotational symmetry simplified the high-dimensional surface matching problem into a tractable 1D profile-curve registration task, avoiding polar singularities on toroidal surfaces and providing a clean analytical setting for axisymmetric shape analysis.

\paragraph{Declaration of AI Assistance.}
During the preparation of this manuscript, the authors used Google AI (Gemini) to assist with language refinement, LaTeX formatting, and editorial clarity. After using this tool, the authors thoroughly reviewed, verified, and edited all mathematical derivations and text, taking full responsibility for the final content of the publication.

\end{document}